\documentclass[12pt,reqno, oneside]{amsart}
\makeatletter
\@namedef{subjclassname@2020}{%
  \textup{2020} Mathematics Subject Classification}
\makeatother
\usepackage[utf8]{inputenc}
\usepackage[T1]{fontenc}
\usepackage{lmodern}
\usepackage{amsmath,amssymb,amsthm,mathtools}
\usepackage[margin=2.6cm]{geometry}
\usepackage{enumitem}
\usepackage{booktabs}
\usepackage{float}
\usepackage[dvipsnames]{xcolor}
\usepackage{hyperref}
\hypersetup{colorlinks=true,linkcolor=NavyBlue,citecolor=NavyBlue,urlcolor=NavyBlue}

\numberwithin{equation}{section}
\newtheorem{theorem}{Theorem}[section]
\newtheorem{lemma}[theorem]{Lemma}

\newtheorem{proposition}[theorem]{Proposition}
\newtheorem{corollary}[theorem]{Corollary}
\theoremstyle{definition}
\newtheorem{definition}[theorem]{Definition}
\newtheorem{remark}[theorem]{Remark}

\newcommand{\R}{\mathbb R}
\newcommand{\C}{\mathbb C}

\newcommand{\Econf}{E_{\rm conf}}
\newcommand{\pst}{p_{\rm str}}
\newcommand{\norm}[1]{\lVert #1\rVert}
\newcommand{\Sig}{\Sigma}

\title[$\Sigma$-scattering below Strauss for NLS]
{Quantitative $\Sigma$-Scattering Below the Strauss Exponent for NLS}
\author[J. Bellazzini, L. Forcella, V. Georgiev, T. Ozawa]{Jacopo Bellazzini, Luigi Forcella, Vladimir Georgiev, and Tohru Ozawa}

\address[J. Bellazzini]{Department of Mathematics, University of Pisa, Largo Bruno Pontecorvo, 5, 56127, Pisa, Italy}
\email{jacopo.bellazzini@unipi.it}

\address[L. Forcella]{Department of Mathematics, University of Pisa, Largo Bruno Pontecorvo, 5, 56127, Pisa, Italy}
\email{luigi.forcella@unipi.it}

\address[V. Georgiev]{Department of Mathematics, University of Pisa, Largo Bruno Pontecorvo, 5, 56127, Pisa, Italy}
\email{vladimir.simeonov.gueorguiev@unipi.it}

\address[T. Ozawa]{Department of Applied Physics, Waseda University, 3-4-1, Okubo, Shinjuku-ku, Tokyo 169-8555, Japan}
\email{txozawa@waseda.jp}

\subjclass[2020]{35Q55, 35P25, 35J20.}

\keywords{Nonlinear Schr\"odinger equation, scattering, mass-subcritical equation}

\begin{document}
\begin{abstract}
We study scattering in the Fourier invariant weighted Sobolev space $\Sigma_n$ for the defocusing mass-subcritical nonlinear Schrödinger equation in $\mathbb R^n$, $n\geq 1$. We establish scattering below the Strauss exponent $\pst(n)$ for initial data of arbitrary size in $\Sigma_n$, with an explicit quantitative dependence of the admissible range of nonlinear powers on the size of the initial data. Our approach is based on a single-time criterion that provides uniform control of the Galilei generators and, consequently, scattering in $\Sigma_n$.
\end{abstract}	
	
\maketitle

\section{Introduction and main results}
We consider the Cauchy problem
\begin{equation}\label{eq:nls}
\begin{cases}
 i\partial_tu+\tfrac12\Delta u=|u|^{p-1}u,\\
  u(0,x)=u_0(x),\qquad x\in\R^n,
 \end{cases}
\end{equation}
where $u:\R\times\R^n\to\C$, $n\ge1$, $\Delta$ is the standard Laplace operator in $\R^n$, and 
\begin{equation}\label{range-p}
    p\in\left(1,1+\frac4n \right).
\end{equation}
Equation \eqref{eq:nls} is invariant under the scaling $u\mapsto u_\lambda$, where
\begin{equation}\label{NLS-s-scaling}
  u_\lambda(t,x)
  :=\lambda^{\frac{2}{p-1}}u(\lambda^2t,\lambda x),
  \qquad \lambda>0,
\end{equation}
and the  $\dot H^{s_c}(\mathbb R^n)$-norm of a solution, with  $s_c=\frac{n}{2}-\frac{2}{p-1}$, is  invariant under the same scaling. In particular, $s_c=0$
precisely when $p=1+\frac4n$, corresponding to the
mass-critical space $L^2(\mathbb R^n)$, whereas $s_c<0$
throughout the mass-subcritical range \eqref{range-p}. Thus, the range of nonlinearities is referred to as  the mass-subcritical regime, since the mass corresponds to the $L^2$-norm of a solution to \eqref{eq:nls}, and the latter is conserved along the flow.

We consider initial data $u_0\in\Sig_n$, where \[
\Sig_n=\{f\in H^1(\mathbb R^n)\, \hbox{ : } \, |x|f \in L^2(\mathbb R^n)\}
\]
endowed with norm \[\norm{f}_{\Sig_n}^2=\norm{f}_{H^1(\mathbb R^n)}^2+\norm{|x|f}_{L^2(\mathbb R^n)}^2.\]
\noindent It is well known that, for any $u_0\in\Sig_n$, there exists
a unique solution $u\in C(I_{\max};\Sig_n)$ to
\eqref{eq:nls}. Moreover, by the blowup alternative and the defocusing nature of the equation, the solution is global, namely
$I_{\max}=\mathbb R$; see the classical reference by Cazenave \cite{C03}. Furthermore,
the following quantities are conserved
along the flow (see \cite{C03} for a proof by a regularization argument, or Ozawa \cite{OzawaCV} for a direct proof based on Strichartz regularity): the mass
\begin{equation*}
M(u(t))
=
\int_{\mathbb R^n}|u(t,x)|^2\,dx,
\end{equation*}
and the energy
\begin{equation*}
E(u(t))
=
\frac14\int_{\mathbb R^n}|\nabla u(t,x)|^2\,dx
+
\frac{1}{p+1}
\int_{\mathbb R^n}|u(t,x)|^{p+1}\,dx.
\end{equation*}
Solutions to \eqref{eq:nls} exist and are global, see \cite{C03}.  Once global existence has been established, a natural
question concerns the long-time behaviour of solutions. 
Roughly speaking, scattering means that the nonlinear
evolution approaches a solution of the free Schr\"odinger
equation as time tends to infinity.
We recall the precise definition below.
Throughout the paper,
$U(t)=e^{i \frac t2\Delta}$ denotes the free Schr\"odinger
propagator.

\begin{definition}\label{def_sca}
Let $Y=Y(\R^n)$ be a Banach space on which $U(t)$ acts as a strongly
continuous group, and let $u\in C(\R;Y)$ solve \eqref{eq:nls}.
We say that $u$ scatters forward (respectively, backward) in $Y$
if there exists $u_+\in Y$ (respectively, $u_-\in Y$) such that
\begin{equation}\label{def-scattering}
 \lim_{t\to\pm\infty}\norm{U(-t)u(t)-u_\pm}_Y=0.
\end{equation}
\end{definition}
The scattering theory for \eqref{eq:nls} has a long history which dates back to the early works by Strauss \cite{Strauss74,Strauss78,Strauss81,Strauss81b}. The topology of the space $Y$ in Definition \ref{def_sca} plays a crucial role in establishing the scattering of solutions. For initial data in $\Sig_n$ and
$1+\frac2n<p<1+\frac4n$, the so-called short range interval, Tsutsumi and Yajima \cite{TY84} proved convergence in
$L^2(\R^n)$, and Burq, Georgiev, Tzvetkov, and Visciglia \cite{BGTV} proved
convergence in $H^1(\R^n)$. Hayashi and Ozawa \cite[Remark~2]{HO88}
obtained $L^2(\R^n)$ scattering for data $u_0\in L^2(\R^n)$ with $xu_0\in L^2(\R^n)$. For analogous results with
fractional weights, see the recent paper by Shen and Wu \cite{SW23}. In the long-range regime $1<p\le1+\frac2n$, only the zero solution
scatters in $L^2(\R^n)$ for data in $\Sig_n$ \cite{Strauss74,Barab}.\smallskip

Convergence in $Y=\Sig_n$ requires in addition that
$xU(-t)u(t)$ converge in $L^2(\R^n)$. So far, positive scattering results in this topology require an extra condition concerning the range of exponents of the nonlinear term. More precisely, differently from the $L^2(\R^n)$ and $H^1(\R^n)$ spaces, they do not cover the whole short range interval, and a lower bound $\pst>1+\frac2d$ appears. In 1978 Strauss \cite{Strauss78} determined the power $1+\sqrt2>2$
in the study of small-amplitude Schr\"odinger scattering in two space
dimensions. His later works on low-energy scattering
\cite{Strauss81,Strauss81b} puts this exponent in a general
dispersive setting. To see the origin of the exponent in dimension $n$,
consider the free time-decay estimate
\[
  \|U(t)g\|_{L^{p+1}(\R^n)}\le C |t|^{-a(p)}\|g\|_{L^{\frac{p+1}{p}}(\R^n)},
  \qquad a(p)=n\left(\frac12-\frac1{p+1}\right).
\]
If a solution has this decay at infinity, then
$\||u(t)|^{p-1}u(t)\|_{L^{\frac{p+1}{p}}(\R^n)}=\|u(t)\|_{L^{p+1}(\R^n)}^p\le C t^{-p a(p)}$.
This upper bound is integrable in time precisely when
\[
  p\,a(p)>1
  \quad\Longleftrightarrow\quad S_n(p):=np^2-(n+2)p-2>0 .
\]
At equality the time integral of the bound diverges logarithmically.  For the NLS equation \eqref{eq:nls}, the Strauss  exponent is
\[
\pst(n)
=
\frac{n+2+\sqrt{n^2+12n+4}}{2n},
\]
and it is defined as the positive root of the polynomial $S_n(p)$ above.  It satisfies
\[
1+\frac2n<\pst(n)<1+\frac4n.
\]
 We write $\pst=\pst(n)$ when the dimension is fixed.
Moreover, denoting by $p_-$ the negative root of $S_n$, we have
\begin{equation}\label{eq:S}
-S_n(p)
=
n(\pst-p)(p-p_-),
\qquad
0\le -S_n(p)\le C(\pst-p),
\quad 1\le p\le\pst.
\end{equation}

\noindent For $\pst(n)<p<1+\frac4n$,
Tsutsumi \cite{T85} proved scattering in $\Sig_n$
for every initial datum in $\Sig_n$. See also Cazenave and Weissler
\cite{CW92} for the pseudoconformal approach. At $p=\pst(n)$
the weighted scattering theorem of Nakanishi and Ozawa \cite{NONO02}
gives convergence of $xU(-t)u(t)$ in $L^2(\R^n)$. Combined with the
$H^1(\R^n)$ convergence of \cite{BGTV}, this yields scattering in $\Sig_n$.\smallskip

Below $\pst(n)$, the construction of wave operators for prescribed
final states by Ginibre, Ozawa, and Velo \cite{GOV94} leaves open which initial data belong to
their range. Small-data results apply in part of this interval
\cite{CW92,NONO02,BFGV26}. Moreover, a smallness condition on a scaling-invariant quantity allows for initial data with arbitrarily large $\Sig_n$-norm
\cite[Corollary~1.10]{BFGV26}. Killip, Masaki, Murphy, and Vi\c{s}an
\cite{KMMV17} proved a conditional scattering theorem in a scaling-critical
weighted space. For small data and nonlinearities without gauge invariance,
see Kawamoto, Masaki, and Miyazaki \cite{KMM25,KMM26}.
Let us also mention that a similar question concerns the semilinear wave equation on $\R^n$, $n\ge2$. We refer the reader to \cite{Strauss81, John79, Glassey81a, Glassey81b, Sideris84, GLS97,Tataru01, Schaeffer85, Zhou07}. See also the survey \cite{WY12}.

\subsection{Main results} The aim of the present paper is to establish scattering in $\Sig_n$ below the Strauss exponent without imposing
any smallness assumption on the initial datum.
More precisely, we prove that, for every bounded subset
of $\Sig_n$, we can prove scattering below $\pst$ in a quantitative way.
To the best of our knowledge, Theorem \ref{thm:main}, see below, provides the first
large-data scattering result in the full $\Sig_n$
topology for nonlinear powers strictly below the
Strauss exponent. 
\smallskip

In addition to the conserved energy $E$ we use the pseudoconformal
energy associated with the Galilei generators
\[
J(t)=x+it\nabla,
\]
which is defined by 
\begin{equation}\label{eq:energies}
 \Econf(t)=\frac14\norm{J(t)u(t)}_{L^2(\R^n)}^2+\frac{t^2}{p+1}\norm{u(t)}_{L^{p+1}(\R^n)}^{p+1}.
\end{equation}

To state our main achievement, and its  dimension dependence, we recall the Gagliardo-Nirenberg interpolation inequality
\begin{equation}\label{eq:GN}
 \norm g_{L^\rho(\R^n)}\le C\norm g_{L^{p+1}(\R^n)}^{1-\theta}\norm{\nabla g}_{L^2(\R^n)}^\theta,
 \qquad \frac n\rho=(1-\theta)\frac n{p+1}+\theta\left(\frac n2-1\right),
\end{equation}
where the pairs $(\rho,\theta)$ are defined in Table~\ref{tab:parameters} below.
In dimension two we fix a finite $\rho>2+\sqrt2$ throughout.
In dimension one we use the convention $1/\infty=0$.

\begin{table}[H]
\centering
\label{tab:parameters}
\smallskip
\renewcommand{\arraystretch}{1.32}
\begin{tabular*}{\linewidth}{@{\extracolsep{\fill}}lccc@{}}
\toprule
Exponent & $n=1$ & $n=2$ & $n\ge3$ \\
\midrule
\addlinespace[6pt]
$\pst(n)$
 & $\dfrac{3+\sqrt{17}}{2}$
 & $1+\sqrt2$
 & $\dfrac{n+2+\sqrt{n^2+12n+4}}{2n}$ \\\addlinespace[8pt]
$\rho$
 & $\infty$
 & $2+\sqrt2<\rho<\infty$
 & $\dfrac{2n}{n-2}$ \\\addlinespace[7pt]
$\theta$
 & $\dfrac{2}{p+3}$
 & $1-\dfrac{p+1}{\rho}$
 & $1$ \\\addlinespace[7pt]
$\kappa_p$
 & $\dfrac{p-3}{2}$
 & $(p-1)\left(1-\dfrac1\rho\right)-1$
 & $\dfrac{(n+2)(p-1)}{4}-1$ \\\addlinespace[7pt]
$\gamma_n$
 & $2$
 & $1+\dfrac{2}{\rho-2-\sqrt2}$
 & $1$ \\\addlinespace[2pt]
\bottomrule
\end{tabular*}
\caption{Exponents in the single-time criterion and in Theorem \ref{thm:main}}
\end{table}
We denote by $W_+$ the forward wave operator in $\Sig_n$: if $u_+\in\Sig_n$ and there is a global solution $u\in C(\R;\Sig_n)$ of \eqref{eq:nls} such that $\lim_{t\to+\infty}\norm{U(-t)u(t)-u_+}_{\Sig_n}=0$, then this solution is unique for $p$ satisfying 
\begin{equation}\label{eq:thresholds}
 \frac{1+\pst}{2}+\frac{1}{n\left(1-\frac1\rho\right)}\le p\le\pst.
\end{equation}
(see Lemma~\ref{lem:unique} below), and we set $W_+(u_+):=u(0)$.\medskip 

We can state our main result. 

\begin{theorem}\label{thm:main}
Let $n\ge1$ and fix $\rho$ as in Table~\ref{tab:parameters}.
There are constants $c,C>0$, independent of $R$, $p$ and $u_0$, such that
for every $R\ge1$ and every $p$ satisfying \eqref{eq:thresholds} and
\[
 0\le\pst-p\le cR^{-(\pst+1)\gamma_n},
\]
every solution $u$ of \eqref{eq:nls} with $\|u_0\|_{\Sig_n}\le R$ satisfies
\begin{equation}\label{eq:main-a}
 \sup_{t\ge0}\norm{J(t)u(t)}_{L^2(\R^n)}^2
 \le C\exp\left(CR^{(\pst+1)\gamma_n}\right).
\end{equation}
In particular, $u$ scatters forward in $\Sig_n$ to a state $u_+\in\Sig_n$
and $u_0=W_+(u_+)$. Thus the range of the forward wave operator
$W_+$ contains the entire closed ball of radius $R$ in $\Sig_n$.
\end{theorem}

Let us emphasize that the bound \eqref{eq:main-a} is enough to obtain scattering in $\Sig_n$ as a consequence of the following general $\Sig_n$-scattering characterization theorem.
\begin{theorem}[\cite{BFGV26}]\label{thm:char}
Suppose $1+\max\left\{\frac2n,\frac{4}{n+2}\right\}<p<1+\frac4n$.
A global solution $u\in C(\R;\Sig_n)$ of \eqref{eq:nls}
scatters forward in $\Sig_n$ if and only if
\[
\sup_{t\geq 0} \norm{J(t)u(t)}_{L^2(\R^n)}<\infty.
\]
The analogous equivalence holds for backward scattering.
\end{theorem}

\begin{remark}\label{rem:radius}
  By Remark~\ref{rem:params}(i) below, the lower endpoint in
\eqref{eq:thresholds} lies strictly below $\pst$. Decreasing $c$
so that it does not exceed this gap, we may take
$\varepsilon_n(R)=cR^{-(\pst+1)\gamma_n}$. For $R<1$ one may use the unit ball. Applying
Theorem~\ref{thm:main} to $\overline{u}(-t,x)$ also gives backward
scattering for the same interval of powers.
\end{remark}

A key ingredient in our argument is a single-time
criterion for the uniform boundedness of the
pseudoconformal gradient, see Lemma \ref{lem:criterion}.
More precisely, we show that if a suitable quantity,
involving the pseudoconformal gradient and a decaying
power of time, is sufficiently small at some time $T$,
then the pseudoconformal gradient remains uniformly
bounded for all subsequent times.
The crucial point is that this smallness condition
is required only at one time.

\noindent To find such a time, we exploit the integrated
pseudoconformal identity, which yields
\[
\min_{1\le T\le e^L}
T^{-2+\frac{n(p-1)}{2}}\|J(T)u(T)\|_{L^2(\R^n)}^2
\le \frac{CR^{\pst+1}}{L}.
\]
Below the Strauss exponent, however, the single-time
criterion involves an additional residual power of time $T^{d(p)}$ after applying the pseudoconformal bound, 
where $d(p)>0$ is defined through 
\begin{equation}\label{eq:kd}
\begin{aligned}
 d(p)&=\frac{(p-1)\theta}2\left(2-\frac{n(p-1)}2\right)-\kappa_p,\\
 \kappa_p&=n(p-1)\left(\frac12-\frac1\rho\right)-\frac1k
 =\frac{n(p-1)}2\left(1-\frac1\rho\right)-1,
\end{aligned}
\end{equation}
Here, $\kappa(p)$ is a decay rate in time, and  $d(p)$  satisfies $d(p)\lesssim \pst-p$.
By choosing $L$ appropriately, we balance the smallness
provided by the averaged estimate against the growth
of this factor.
This leads to an explicit quantitative condition
on the distance of $p$ from the Strauss exponent
in terms of the size of the initial data.

\section{Parameters, identities, basic estimates}\label{sec:time} Since now on, the Lebesgue norms $L^\rho(\R^n)$ are defined simply by $\|\cdot\|_{\rho}$ and the domain dependence is omitted if it coincides with the whole space. We use the Strichartz estimates in the form of \cite{KT98}.
Let $I$ be an interval, $t_0\in I$, and let $u$ be a solution to
\[
\begin{cases}
i\partial_tu+\frac12\Delta u=F \quad\text{on } I,\\
u({t_0},x)=u_{t_0}(x).
\end{cases}
\]
Then
\begin{equation*}
\|u\|_{L^{q}_t(I; L^{r}_x)}\lesssim  \|u_{ t_0}\|_{2}+\|F\|_{L^{\tilde q'}_t(I;L^{\tilde r'}_x)}
\end{equation*}
for any $(q, r)$ and $(\tilde q,\tilde r)$ satisfying the admissibility conditions
\begin{equation}\label{eq:admissibility}
  \frac2q=n\left(\frac12-\frac1r\right),
  \qquad
    (q, r, n)\neq(2,\infty,2),
\end{equation}
where $q,r\ge2$ and the same conditions hold for
$(\tilde q,\tilde r)$. Equivalently, the spatial exponent ranges over
$[2,\infty]$ for $n=1$, $[2,\infty)$ for $n=2$, and
$[2,2n/(n-2)]$ for $n\ge3$.
For the choice of $\rho$ in Table~\ref{tab:parameters}, define
\begin{equation}\label{eq:exponents}
 \frac1r=\frac12-\frac{p-1}{2\rho},\qquad
 \frac2q=\frac{n(p-1)}{2\rho},\qquad
 \frac1k=1-\frac{n(p-1)}{2\rho}.
\end{equation}
Then $(q,r)$ is Schr\"odinger-admissible and $q,r\ge2$. For $n=1$ we have
$(q,r)=(\infty,2)$ and $k=1$. For $n\ge2$, we have $q>2$
by $p<1+\frac4n$ and $\rho>2$. The H\'older identities $\frac1{r'}=\frac{p-1}{\rho}+\frac1r$ and $\frac1{q'}=\frac1k+\frac1q$
give, by the H\"older inequality, the estimate
\begin{equation}\label{eq:hold}
 \norm{|u|^{p-1}Z}_{L_t^{q'}L_x^{r'}}
 \le\norm{\norm{u(t)}_\rho^{p-1}}_{L_t^k}\norm Z_{L_t^qL_x^r},
\end{equation}
for any space-time function $Z$.
\begin{proposition}\label{prop:d}
 For $1\le p\le\pst$ and every pair $(\rho,\theta)$ satisfying
the scaling relation in \eqref{eq:GN} with $0\le\theta\le1$,
\begin{equation}\label{eq:dformula}
 d(p)=-S_n(p)\frac{2+\theta(p-1)}{4(p+1)}.
\end{equation}
In particular, $d(\pst)=0$ and $0\le d(p)\le C(\pst-p)$ for $1\le p\le\pst$, with $C$ independent of $p$.
\end{proposition}
\begin{proof}
The scaling relation in \eqref{eq:GN} gives
\[
 \frac{n(p-1)}{2\rho}=\frac{p-1}2\left(\frac{n(1-\theta)}{p+1}+\frac{\theta(n-2)}{2}\right).
\]
Substituting into \eqref{eq:kd}, we obtain
\[
 \begin{aligned}
 d(p)&=1-\frac{n(p-1)}2+\frac{n(p-1)}{2(p+1)}\\
 &\quad+\theta(p-1)\left(\frac{n+2}4-\frac{n(p-1)}4-\frac n{2(p+1)}\right)\\
 &=-\frac{S_n(p)}{2(p+1)}-\theta(p-1)\frac{S_n(p)}{4(p+1)}.
 \end{aligned}
\]
This proves \eqref{eq:dformula}. The last bound follows from \eqref{eq:S}, since $0\leq\theta\leq 1$.
\end{proof}
\begin{remark}\label{rem:params}
 \textup{(i)} By \eqref{eq:kd}, $\kappa_p>0$ exactly when
$p>1+\frac{2}{n\left(1-\frac1\rho\right)}$. This threshold equals $3$ in dimension one
and $1+\frac{\rho}{\rho-1}$ in dimension two. Both are strictly below
the corresponding Strauss exponent, since $\rho>2+\sqrt2$ for $n=2$.
For $n\ge3$, the threshold is $1+\frac{4}{n+2}$, and
\[
 S_n\left(1+\frac4{n+2}\right)=-\frac{32}{(n+2)^2}<0.
\]
Since $\kappa_p$ is affine and increasing in $p$, \eqref{eq:thresholds}
therefore gives $\kappa_p\ge\frac{\kappa_{\pst}}2>0$.
In particular, the entire interval lies in the range of
Theorem~\ref{thm:char}.\smallskip

\noindent\textup{(ii)} The choice of time in Lemma~\ref{lem:select} relies on the bound
\begin{equation}\label{eq:gamma}
 1+\frac{2(1-\theta)}{(p+1)\theta}\le\gamma_n.
\end{equation}
Table~\ref{tab:parameters} gives equality for $n=1$ and $n\ge3$.
For $n=2$ the left-hand side is $1+\frac{2}{\rho-p-1}$, which is bounded
by $\gamma_2$ because $p+1\le2+\sqrt2<\rho$.
\end{remark}

\section{Pseudoconformal estimates and scattering criterion}
Throughout this section, $p$ satisfies \eqref{eq:thresholds},
$R\ge1$ and $\|u_0\|_{\Sig_n}\le R$. We write $u$ for the global
solution of \eqref{eq:nls}. The constants in the estimates are
independent of $p$, $R$ and $u_0$. We set
\begin{equation}\label{eq:beta}
     \beta=2-\frac{n(p-1)}2.
\end{equation}
\begin{lemma}\label{lem:pc}
 For $\beta$ as in \eqref{eq:beta} and $\Econf$ as in
\eqref{eq:energies}, the following identity holds for $t\ge1$.
\begin{equation}\label{eq:pc}
 t^{-\beta}\Econf(t)+\frac\beta4\int_1^t s^{-\beta-1}\norm{J(s)u(s)}_2^2\,ds=\Econf(1).
\end{equation}
\end{lemma}
\begin{proof}
Let $\displaystyle V(t)=\int|x|^2|u(t,x)|^2\,dx$ be the virial
functional for a solution in $\Sig_n$.
The virial identities for finite-variance solutions
\cite{C03}, with the normalization in \eqref{eq:nls}, give
$V'(t)=2\operatorname{Im}\int\bar u\,x\cdot\nabla u\,dx$ and
\[
 V''(t)=2\norm{\nabla u(t)}_2^2+\frac{2n(p-1)}{p+1}\norm{u(t)}_{p+1}^{p+1}.
\]
Since by expanding the norm we get   $\norm{J(t)u(t)}_2^2=V(t)-tV'(t)+t^2\norm{\nabla u(t)}_2^2$, we have the identity   $\Econf(t)=\frac14(V-tV')+t^2E$. Therefore,
\[
 \Econf'(t)=\frac{\beta t}{p+1}\norm{u(t)}_{p+1}^{p+1},\qquad \text{and} \qquad
 \frac d{dt}\left(t^{-\beta}\Econf(t)\right)=-\frac{\beta t^{-\beta-1}}{4}\norm{J(t)u(t)}_2^2.
\]
Integration over $[1,t]$ gives \eqref{eq:pc}. 
\end{proof}

\begin{lemma}\label{lem:unit}
If $R\ge1$ and $\|u_0\|_{\Sig_n}\le R$, then
$\sup_{0\le t\le1}\norm{J(t)u(t)}_2^2+\Econf(1)\le CR^{\pst+1}$.
\end{lemma}
\begin{proof}
Gagliardo--Nirenberg and conservation of energy give
\[
 E\le CR^{p+1}\le CR^{\pst+1},\qquad \norm{\nabla u(t)}_2^2\le CR^{\pst+1}.
\]
By Cauchy--Schwarz,
$|V'(t)|\le2\sqrt{V(t)}\|\nabla u(t)\|_2$.
Integrating the resulting estimate for
$\frac{d}{dt}\sqrt{V(t)+\varepsilon}$ and letting $\varepsilon\to0^+$
gives, for $0\le t\le1$,
\[
  \|xu(t)\|_2\le\|xu_0\|_2+\int_0^t\|\nabla u(s)\|_2\,ds
      \le R+C R^{(\pst+1)/2}.
\]
The bound follows from $J(t)=x+it\nabla$ and
$\Econf(1)\le\frac14\|J(1)u(1)\|_2^2+E$.
\end{proof}

\begin{corollary}\label{cor:18}
 Let $\beta$ be as in \eqref{eq:beta}. If $\|u_0\|_{\Sig_n}\le R$,
then for $t\ge1$ we have
\begin{equation}\label{eq:pc-bounds}
\begin{aligned}
    \norm{J(t)u(t)}_2^2&\le CR^{\pst+1}t^\beta,\\
 t^{n(p-1)/2}\norm{u(t)}_{p+1}^{p+1}&\le CR^{\pst+1},
\end{aligned}
\end{equation}
and
\begin{equation}\label{eq:int-pc}
 \int_1^\infty s^{-\beta-1}\norm{J(s)u(s)}_2^2\,ds\le C_0R^{\pst+1},
\end{equation}
where $C_0=\frac{8C}{4-n(\pst-1)}$.
\end{corollary}
\begin{proof}
Since $\beta\ge 2-\frac{n(\pst(n)-1)}{2}>0$, both terms on the left of \eqref{eq:pc} are nonnegative. Hence
\[
 t^{-\beta}\Econf(t)\le\Econf(1)\le CR^{\pst+1}.
\]
Using the definition of $\Econf$, see \eqref{eq:energies}, we obtain
\begin{equation}\label{eq:p-control}
\begin{aligned}
     \frac14t^{-\beta}\norm{J(t)u(t)}_2^2&\le CR^{\pst+1},\\
 \frac{t^{2-\beta}}{p+1}\norm{u(t)}_{p+1}^{p+1}&\le CR^{\pst+1}.
\end{aligned}
\end{equation}
Since $2-\beta=\frac{n(p-1)}{2}$, the  above estimates give \eqref{eq:pc-bounds}. Returning to \eqref{eq:pc}, we have
\[
 \int_1^t s^{-\beta-1}\norm{J(s)u(s)}_2^2\,ds\le\frac{4C}{\beta}R^{\pst+1}\le\frac{8C}{4-n(\pst-1)}R^{\pst+1},
\]
 and by letting $t\to\infty$ we get \eqref{eq:int-pc}.
\end{proof}

\begin{lemma}\label{lem:spatial}
With $(\rho,\theta)$ as in Table~\ref{tab:parameters}, the following
bound holds for $t\ge1$.
\begin{equation}\label{eq:spatial}
 \norm{u(t)}_\rho\le CR^{\frac{(\pst+1)(1-\theta)}{p+1}}t^{-n\left(\frac12-\frac1\rho\right)}
 \norm{J(t)u(t)}_2^\theta.
\end{equation}
\end{lemma}
\begin{proof}
Let us define $v(t,z)=t^{\frac{n}{2}}e^{-it\frac{|z|^2}{2}}u(t,tz)$.
Then, by straightforward computations,
\[
\begin{aligned}
   \norm{\nabla_zv(t)}_2^2&=\norm{J(t)u(t)}_2^2,\\
 \norm{u(t)}_\rho&=t^{- n\left(\frac12-\frac1\rho\right)}\norm{v(t)}_\rho,\\
  \norm{v(t)}_{p+1}^{p+1}&=t^{\frac{n(p-1)}{2}}\norm{u(t)}_{p+1}^{p+1}\le CR^{\pst+1},
\end{aligned}
\]
where in the last estimate we used \eqref{eq:p-control}.
The conclusion follows by the Gagliardo-Nirenberg inequality \eqref{eq:GN}.
\end{proof}
The next lemma shows how a bound at a single time controls the
pseudoconformal gradient at every later time.
\begin{lemma}\label{lem:criterion}
 Let the parameters $\pst, \theta, \kappa_p$ be as summarized in Table \ref{tab:parameters}. There exist constants $C_1\ge1$ and $\eta_*>0$ such that, if $T\ge1$ and
\begin{equation}\label{eq:crit}
 R^{\frac{(\pst+1)(p-1)(1-\theta)}{p+1}}T^{-\kappa_p}
 \left(\norm{J(T)u(T)}_2^2\right)^{(p-1)\theta/2}\le\eta_*,
\end{equation}
then
\[
 \sup_{t\ge T}\norm{J(t)u(t)}_2^2\le4C_1^2\norm{J(T)u(T)}_2^2.
\]
\end{lemma}
\begin{proof}
For a time interval $I=[T,S]$, set the Strichartz norm
\[
Y_I=\norm{J(\cdot)u}_{L^\infty_t(I;L^2_x)}+\norm{J(\cdot)u}_{L^q_t(I;L^r_x)},
\]
where $(q,r)$ is the admissible pair defined in \eqref{eq:exponents}.
Here $Y_I$ is finite on compact intervals by the local theory
in $\Sig_n$. The commutator identity and the gauge-covariant chain rule give
\[
 (i\partial_t+\tfrac12\Delta)J(t)u=J(t)(|u|^{p-1}u),\qquad
 |J(t)(|u|^{p-1}u)|\le p|u|^{p-1}|J(t)u|.
\]
Indeed, writing $F(z)=|z|^{p-1}z$ and
$M_t(x)=e^{i\frac{|x|^2}{2t}}$, we have
$J(t)=itM_t\nabla M_t^{-1}$ and $F(M_tz)=M_tF(z)$.
The real derivative of $F$ has operator norm $p|z|^{p-1}$, so
the chain rule holds also for $1<p<2$. The Duhamel formula reads
\[
 J(t)u(t)=U(t-T)J(T)u(T)
       -i\int_T^t U(t-s)J(s)F(u(s))\,ds .
\]
Strichartz estimates, \eqref{eq:hold} with $Z=J(t)u(t)$, H\"older inequality using \eqref{eq:kd}, and
\eqref{eq:spatial}  give, with $C_1\ge2$,
\[
 Y_I\le C_1\norm{J(T)u(T)}_2+
 C_3R^{\frac{(\pst+1)(p-1)(1-\theta)}{p+1}}T^{-\kappa_p}Y_I^{1+(p-1)\theta}.
\]
Here we used the crucial integrability property
\begin{equation}\label{est-C1}
 \norm{t^{-n(p-1)\left(\frac12-\frac1\rho\right)}}_{L^k(T,\infty)}=(k\kappa_p)^{-\frac1k}T^{-\kappa_p},
\end{equation}
with constants uniform because $\kappa_p\ge\frac{\kappa_{\pst}}{2}>0$ and $k\ge1$.
Recall that $k$ is defined by \eqref{eq:exponents}.
A continuity argument in $S$ closes the bootstrap under \eqref{eq:crit}. For $u\not\equiv0$ we have $\|J(T)u(T)\|_2>0$. Indeed,
otherwise $M_T^{-1}u(T)$ would be a constant in $L^2(\R^n)$, hence
zero. Put
\[
  A=C_1\|J(T)u(T)\|_2,\quad
  B=C_3R^{\frac{(\pst+1)(p-1)(1-\theta)}{p+1}}T^{-\kappa_p},
  \quad \delta=(p-1)\theta.
\]
Then $Y_I\le A+BY_I^{1+\delta}$. The map $S\mapsto Y_{[T,S]}$ is
continuous on $(T,\infty)$ and
\[
  \lim_{S\downarrow T}Y_{[T,S]}\le2\|J(T)u(T)\|_2\le A .
\]
The factor $2$ allows us to include the endpoint $q=\infty$.
Since $0<\delta\le\pst-1$, condition \eqref{eq:crit} with
$\eta_*=[4C_3(2C_1)^{\pst-1}]^{-1}$ gives $B(2A)^\delta\le1/4$.
At a first crossing $Y_{[T,S]}=2A$ one would obtain
\[
   2A\le A+B(2A)^{1+\delta}\le\tfrac32 A,
\]
a contradiction. Thus $Y_{[T,S]}<2A$ for all $S>T$.
Letting $S\to\infty$ proves the assertion. The zero solution
satisfies the bound trivially.
\end{proof}

We can now select  a time satisfying the scattering criterion.
\begin{lemma}\label{lem:select}
There exists $a_0>0$ such that the following holds. If $\pst-p\le a_0R^{-(\pst+1)\gamma_n}$, then \eqref{eq:crit} holds for some $T\in[1,e^L]$, with $L\le CR^{(\pst+1)\gamma_n}$.
\end{lemma}
\begin{proof}
The left-hand side of \eqref{eq:crit} is
\[
 R^{\frac{(\pst+1)(p-1)(1-\theta)}{p+1}}T^{d(p)}
 \left(T^{-\beta}\norm{J(T)u(T)}_2^2\right)^{(p-1)\theta/2}.
\]
Choose $\eta\in(0,1)$, independent of $p$, so small that $2\eta^{(p-1)\theta}\le\eta_*$; indeed, this is possible because $(p-1)\theta(p)$ is continuous and strictly positive on the the compact set \eqref{eq:thresholds}, hence it is bounded from below by a positive constant $\delta_*$. So we can take $\eta$ such that $2\eta^{(p-1)\theta(p)}\leq 2\eta^{\delta_*}\leq \eta_*$ uniformly in $p$ on the range \eqref{eq:thresholds}. Set
\begin{equation}\label{eq:para-L}
   L=2C_0\eta^{-2}R^{(\pst+1)\gamma},\qquad
 \gamma=1+\frac{2(1-\theta)}{(p+1)\theta}\le\gamma_n. 
\end{equation}
If
\[
 t^{-\beta}\norm{J(t)u(t)}_2^2>
 \eta^2R^{-\frac{2(\pst+1)(1-\theta)}{(p+1)\theta}}
\]
for every $t\in[1,e^L]$, then
\[
 \int_1^{e^L}s^{-\beta-1}\norm{J(s)u(s)}_2^2\,ds
 >\eta^2R^{-\frac{2(\pst+1)(1-\theta)}{(p+1)\theta}}\int_1^{e^L}\frac{ds}{s}
 =2C_0R^{\pst+1},
\]
which contradicts \eqref{eq:int-pc}. Consequently, there exists $T\in[1,e^L]$ such that
$ T^{-\beta}\norm{J(T)u(T)}_2^2\leq
 \eta^2R^{-\frac{2(\pst+1)(1-\theta)}{(p+1)\theta}}$, and the left-hand side of \eqref{eq:crit} is bounded by $\eta^{(p-1)\theta}T^{d(p)}$. Recall, by Proposition~\ref{prop:d}, that $0\leq d(p)\leq C(\pst-p)$, with $C$ independent of $p$. Therefore, since $\log T\leq L$, we have by definition of the parameters as in \eqref{eq:para-L} that
\[
\begin{aligned}
    d(p)&\log T\leq d(p)L\leq C(\pst-p)L\\
    &\leq 2CC_0\eta^{-2}R^{(\pst+1)(\gamma-\gamma_n)}a_0\\
    &\leq 2CC_0\eta^{-2}a_0,
\end{aligned}
\]
where in the last step we used $\gamma\le\gamma_n$ together with $ R\ge1$. At this point by setting $0<a_0\leq \frac{\eta^2\log{2}}{2CC_0}$ we get $ T^{d(p)}\le2$. 
In particular, both $\eta$ and $a_0$ depend only on the fixed parameters of the argument, and are
independent of $p$ and $R$. Combining the preceding estimate with the selection of $T$ gives 
\[
R^{\frac{(\pst+1)(p-1)(1-\theta)}{p+1}}T^{d(p)}
 \left(T^{-\beta}\norm{J(T)u(T)}_2^2\right)^{(p-1)\theta/2}\leq 2\eta^{(p-1)\theta}\leq2\eta^{\delta_*}\leq \eta_*.
\]
This proves the lemma.
\end{proof}
We finally prove the uniqueness needed to define $W_+$ on
the set of attainable final states.
\begin{lemma}\label{lem:unique}
Let $p$ satisfy \eqref{eq:thresholds} and let $u_+\in\Sig_n$. There is at most one global solution $u\in C(\R;\Sig_n)$ of \eqref{eq:nls} such that $\lim_{t\to+\infty}\norm{U(-t)u(t)-u_+}_{\Sig_n}=0$.
\end{lemma}
\begin{proof}
Let $u_1,u_2$ be two such solutions. Since $xU(-t)=U(-t)J(t)$, we have $\norm{J(t)u_j(t)}_2=\norm{xU(-t)u_j(t)}_2$, which is bounded on $[0,\infty)$, because $t\mapsto xU(-t)u_j(t)$ is continuous in $L^2$ and converges to $xu_+$. Let $v_j$ be associated with $u_j$ as in the proof of Lemma~\ref{lem:spatial}. The Gagliardo-Nirenberg inequality $\norm g_\rho\le C\norm g_2^{1-\theta_0}\norm{\nabla g}_2^{\theta_0}$, with $\theta_0=n\left(\frac12-\frac1\rho\right)\in(0,1]$, and  conservation  of the mass give
\[
 \norm{u_j(t)}_\rho=t^{-n\left(\frac12-\frac1\rho\right)}\norm{v_j(t)}_\rho\le C_*t^{-n\left(\frac12-\frac1\rho\right)},\qquad t\ge1,
\]
where $C_*$ depends on $u_1,u_2$. As in the proof of Lemma~\ref{lem:criterion},
\[
 A(S):=\left\|\norm{u_1(\cdot)}_\rho^{p-1}+\norm{u_2(\cdot)}_\rho^{p-1}\right\|_{L^k(S,\infty)}\le C_*'S^{-\kappa_p}\longrightarrow0\qquad(S\to\infty).
\]
The difference $w=u_1-u_2$ satisfies $\norm{w(t)}_2=\norm{U(-t)u_1(t)-U(-t)u_2(t)}_2\to0$ as $t\to\infty$, and we have the classical estimate
\[
 \left|\,|u_1|^{p-1}u_1-|u_2|^{p-1}u_2\right|\le p\left(|u_1|^{p-1}+|u_2|^{p-1}\right)|w|.
\]
For $1\le S<S'$, the Strichartz estimate on $[S,S']$ with initial time $S'$, together with \eqref{eq:hold}, gives
\[
 \norm w_{L^\infty([S,S'];L^2)}+\norm w_{L^q([S,S'];L^r)}\le C\norm{w(S')}_2+CA(S)\norm w_{L^q([S,S'];L^r)}.
\]
Fix $S$ such that $CA(S)\le\frac12$. Absorbing the last term and letting $S'\to\infty$, we obtain $w=0$ on $[S,\infty)$. By uniqueness for the Cauchy problem in $\Sig_n$, $u_1=u_2$.
\end{proof}

\section{Proof of the main theorem}
\begin{proof}[Proof of Theorem~\ref{thm:main}]
Consider $u_0\in\Sig_n$ with $\norm {u_0}_{\Sig_n}\le R$. By Lemma~\ref{lem:unit},
\[
 \sup_{0\le t\le1}\norm{J(t)u(t)}_2^2\le CR^{\pst+1}.
\]
Choose $0<c\le a_0$ as in Lemma~\ref{lem:select} and
Remark~\ref{rem:radius}. For $0\le\pst-p\le cR^{-(\pst+1)\gamma_n}$,
Lemma~\ref{lem:select} gives a time $T\in[1,e^L]$ satisfying
\eqref{eq:crit}, with $L\le CR^{(\pst+1)\gamma_n}$.
For $1\le t\le T$, we have $t^\beta\le e^{\beta L}\le e^{2L}$.
Thus Corollary~\ref{cor:18} gives
\[
 \sup_{1\le t\le T}\norm{J(t)u(t)}_2^2\le CR^{\pst+1}e^{2L}
 \le C\exp\left(CR^{(\pst+1)\gamma_n}\right).
\]
Lemma~\ref{lem:criterion} gives
\[
 \sup_{t\ge T}\norm{J(t)u(t)}_2^2\le4C_1^2\norm{J(T)u(T)}_2^2\le C\exp\left(CR^{(\pst+1)\gamma_n}\right).
\]
Together these estimates prove \eqref{eq:main-a}.
By Remark~\ref{rem:params}(i), the exponent $p$ belongs to the admissible range of
Theorem~\ref{thm:char}. It follows that $u$ scatters in $\Sig_n$
to some $u_+\in\Sig_n$. By Lemma~\ref{lem:unique}, $u$ is the only
solution scattering to that state. Therefore $u_0=W_+(u_+)$.
\end{proof}

\subsection*{Acknowledgments} JB, LF, and VG are supported by the University of Pisa and by the Ministry of University and Research under the ``PRO3 - Programmazione triennale 2024-2026''. JB, LF, and VG are members of the GNAMPA group of the INdAM. LF and VG   are partially supported by the INdAM-GNAMPA Project, cod. CUP E53C25002010001.
 TO was supported by the Japan Society for the Promotion of Science (JSPS) KAKENHI Grant Number 24H00024 and by the Japan Science and Technology Agency JST [Moonshot R$\&$D][Grant Number JPMJMS25A5]

\subsection*{Declaration of AI-assisted tools} The  key ideas, the overall mathematical strategy, and the original contributions of this work were conceived and developed by the authors. The manuscript has been written by the authors,  who used AI-assisted tools to explore technical aspects of the proofs, check  calculations, and improve the clarity and presentation of the text. The authors take full responsibility for the scientific content of the paper.


\begin{thebibliography}{99}

\bibitem{Barab}
J.~E. Barab.
\newblock Nonexistence of asymptotically free solutions for a nonlinear
  {Schr{\"o}dinger} equation.
\newblock {\em J. Math. Phys.}, {\bf 25}:3270--3273, 1984.


\bibitem{BGTV}
N.~Burq, V.~Georgiev, N.~Tzvetkov, and N.~Visciglia.
\newblock ${H^1}$ scattering for mass-subcritical {NLS} with short-range
  nonlinearity and initial data in ${\Sigma}$.
\newblock {\em Ann. Henri Poincar{\'e}}, {\bf24}(4):1355--1376, 2023.

\bibitem{BFGV26}
J. Bellazzini, L. Forcella, V. Georgiev, and N. Visciglia.
\newblock Pseudoconformal characterizations of scattering in weighted Sobolev spaces for non-scaling-invariant mass-subcritical NLS.
\newblock Preprint, \href{https://arxiv.org/abs/2611.14390}{arXiv:2611.14390} [math.AP], 2026.


\bibitem{C03}
T.~Cazenave.
\newblock {\em Semilinear {S}chr\"{o}dinger equations}, volume~10 of {\em
  Courant Lecture Notes in Mathematics}.
\newblock New York University, Courant Institute of Mathematical Sciences, New
  York; American Mathematical Society, Providence, RI, 2003.


\bibitem{CW92}
T.~Cazenave and F.~B. Weissler.
\newblock Rapidly decaying solutions of the nonlinear {S}chr\"{o}dinger
  equation.
\newblock {\em Comm. Math. Phys.}, {\bf147}(1):75--100, 1992.


 
\bibitem{GLS97}
V.~Georgiev, H.~Lindblad, and C.~D. Sogge.
\newblock Weighted Strichartz estimates and global existence for semilinear wave equations.
\newblock {\em Amer. J. Math.}, {\bf119}(6):1291--1319, 1997.



\bibitem{GOV94}
J.~Ginibre, T.~Ozawa, and G.~Velo.
\newblock On the existence of the wave operators for a class of nonlinear  {Schr{\"o}dinger} equations.
\newblock {\em Ann. Inst. Henri Poincar{\'e}, Phys. Th{\'e}or.},
  {\bf60}(2):211--239, 1994.
 
\bibitem{Glassey81a}
R.~T. Glassey.
\newblock Finite-time blow-up for solutions of nonlinear wave equations.
\newblock {\em Math. Z.}, {\bf177}:323--340, 1981.

\bibitem{Glassey81b}
R.~T. Glassey.
\newblock Existence in the large for $\Box u=F(u)$ in two space dimensions.
\newblock {\em Math. Z.}, {\bf178}:233--261, 1981.
 
 \bibitem{HO88}
N. Hayashi and T. Ozawa.
\newblock Scattering theory in the weighted $L^2(\R^n)$ spaces for some Schr\"odinger equations.
\newblock {\em Ann. Inst. H. Poincar\'e Phys. Th\'eor., {\bf48}(1):17--37, 1988.}
 
\bibitem{John79}
F.~John.
\newblock Blow-up of solutions of nonlinear wave equations in three space dimensions.
\newblock {\em Manuscripta Math.}, {\bf28}:235--268, 1979.
 

\bibitem{KMM25}
M. Kawamoto, S. Masaki, and H. Miyazaki.
\newblock Global well-posedness and scattering in weighted space for nonlinear Schr\"odinger equations below the Strauss exponent without gauge-invariance.
\newblock {\em Math. Ann.}, {\bf 392} (2025), 1051--1097.

\bibitem{KMM26}
M.~Kawamoto, S.~Masaki, and H.~Miyazaki.
\newblock Correction to \cite{KMM25}.
\newblock {\em Math. Ann.}, {\bf396}(1), Paper No.~20, 2026.

\bibitem{KT98}
M.~Keel and T.~Tao.
\newblock Endpoint Strichartz estimates.
\newblock {\em Amer. J. Math.}, {\bf120}(5):955--980, 1998.

 \bibitem{KMMV17}
R.~Killip, S.~Masaki, J.~Murphy, and M.~Vi\c{s}an.
\newblock Large data mass-subcritical NLS: critical weighted bounds imply scattering.
\newblock {\em NoDEA Nonlinear Differ. Equ. Appl.},
{\bf24}, no.~4, Paper No.~38, 33 pp., 2017.


\bibitem{NONO02}
K. Nakanishi and T. Ozawa.
\newblock Remarks on scattering for nonlinear {S}chr\"{o}dinger equations.
\newblock {\em NoDEA Nonlinear Differ. Equ. Appl.}, {\bf9}(1):45--68,  2002.

\bibitem{OzawaCV}
T. Ozawa.
\newblock Remarks on proofs of conservation laws for nonlinear
Schr\"odinger equations.
\newblock Calc. Var. and Partial Differential Equations {\bf 25} (2006), no.~3, 403--408

\bibitem{Schaeffer85}
J.~Schaeffer.
\newblock The equation $u_{tt}-\Delta u=|u|^p$ for the critical value of $p$.
\newblock {\em Proc. Roy. Soc. Edinburgh Sect. A}, {\bf 101}:31--44, 1985.

\bibitem{SW23}
J. Shen and Y. Wu,
\newblock Scattering for defocusing mass sub-critical NLS.
\newblock {\em Mem. Amer. Math. Soc.} {\bf 323} (2026), no.~1646, vi+97 pp.

\bibitem{Sideris84}
T.~C. Sideris.
\newblock Nonexistence of global solutions to semilinear wave equations in high dimensions.
\newblock {\em J. Differential Equations}, {\bf52}(3):378--406, 1984.

\bibitem{Strauss74}
W. A. Strauss.
\newblock Nonlinear scattering theory.
\newblock In {\em Scattering Theory in Mathematical Physics}, pages 53--78, edited by J. A. Lavita and J.-P. Marchand, Reidel, Dordrecht, 1974.

\bibitem{Strauss78}
W.~A. Strauss.
\newblock Everywhere defined wave operators.
\newblock In M.~G. Crandall, editor, {\em Nonlinear Evolution Equations}
(Madison, 1977), pages 85--102. Academic Press, New York, 1978.

\bibitem{Strauss81}
W. A. Strauss.
\newblock Nonlinear scattering theory at low energy.
 \newblock {\em J. Funct. Anal.}, {\bf41}(1):110--133, 1981.

\bibitem{Strauss81b}
W.~A. Strauss.
\newblock Nonlinear scattering theory at low energy. Sequel.
\newblock {\em J. Funct. Anal.}, {\bf43}(3):281--293, 1981.

\bibitem{Tataru01}
D.~Tataru.
\newblock Strichartz estimates in the hyperbolic space and global existence for the semilinear wave equation.
\newblock {\em Trans. Amer. Math. Soc.}, {\bf353}(2):795--807, 2001.

\bibitem{T85}
Y.~Tsutsumi.
\newblock Scattering problem for nonlinear {S}chr\"{o}dinger equations.
\newblock {\em Ann. Inst. H. Poincar\'{e} Phys. Th\'{e}or.}, {\bf43}(3):321--347,
  1985.

\bibitem{TY84}
Y.~Tsutsumi and K.~Yajima.
\newblock The asymptotic behavior of nonlinear {S}chr\"{o}dinger equations.
\newblock {\em Bull. Amer. Math. Soc. (N.S.)}, {\bf11}(1):186--188, 1984.

\bibitem{WY12}
C.~Wang and X.~Yu.
\newblock Recent works on the Strauss conjecture.
\newblock In {\em Recent Advances in Harmonic Analysis and Partial Differential
Equations}, {\em Contemp. Math.}, {\bf581}:235--256, American Mathematical
Society, Providence, RI, 2012. Preprint
\href{https://arxiv.org/abs/1110.4454v2}{arXiv:1110.4454v2}.

\bibitem{YZ06}
B.~T. Yordanov and Q.~S. Zhang.
\newblock Finite time blow up for critical wave equations in high dimensions.
\newblock {\em J. Funct. Anal.}, {\bf231}(2):361--374, 2006.

\bibitem{Zhou07}
Y.~Zhou.
\newblock Blow up of solutions to semilinear wave equations with critical exponent in high dimensions.
\newblock {\em Chinese Ann. Math. Ser. B}, {\bf28}(2):205--212, 2007.

\end{thebibliography}
\end{document}